\documentclass[11pt,reqno]{amsart}
\usepackage{amssymb,mathtools}
\usepackage[T1]{fontenc}
\usepackage{lmodern}
\usepackage[expansion=false]{microtype}
\usepackage[hidelinks]{hyperref}

\newtheorem{theorem}{Theorem}[section]
\newtheorem{proposition}[theorem]{Proposition}
\newtheorem{lemma}[theorem]{Lemma}
\theoremstyle{plain}
\newtheorem{corollary}[theorem]{Corollary}
\theoremstyle{definition}
\newtheorem{definition}[theorem]{Definition}
\theoremstyle{remark}

\DeclareMathOperator{\rank}{rank}
\DeclareMathOperator{\rk}{rk}
\DeclareMathOperator{\HS}{HS}
\DeclareMathOperator{\EL}{EL}
\DeclareMathOperator{\diag}{diag}

\DeclareMathOperator{\Tr}{Tr}
\DeclareMathOperator{\GL}{GL}

\DeclareMathOperator{\UD}{UD}
\newcommand{\C}{\mathbb C}
\newcommand{\Z}{\mathbb Z}
\newcommand{\R}{\mathbb R}

\newcommand{\HH}{\mathcal H}
\newcommand{\A}{\mathcal A}
\newcommand{\ph}{\varphi}
\newcommand{\op}{\mathrm{op}}

\newcommand{\norm}[1]{\lVert #1\rVert}
\newcommand{\ip}[2]{\langle #1,#2\rangle}
\newcommand{\ultlim}{\lim\limits_{\omega}}

\newcommand{\ultraprod}[1]{\mathop{\prod\limits_{\omega}}\nolimits^{#1}}
\newcommand{\rkprod}{\ultraprod{\rk}\GL_{n_k}(\C)}
\newcommand{\HSprod}{\ultraprod{\HS}U(n_k)}
\newcommand{\arxiv}[1]{\href{https://arxiv.org/abs/#1}{\mbox{arXiv:#1}}}
\hypersetup{pdftitle={Non Linear-Sofic Groups Exist},pdfauthor={Benjamin Bachner}}
\AtBeginDocument{\lefthyphenmin=3\relax\righthyphenmin=3\relax}

\title{Non-Linear-Sofic Groups Exist}
\author{Benjamin Bachner}
\date{December 2026}

\begin{document}

\begin{abstract}
We prove that for any non-hyperlinear group $H$ and any
finite field $K$ with $|K|>9$, the group $\EL_3(K[H])$
is not $\C$-linear sofic.
This is proved by a spectral criterion for
unitarizability in measure of rank-asymptotic representations.
\end{abstract}

\maketitle

\section*{AI statement \& acknowledgements}

The main results of this paper were found by ChatGPT (GPT-6.3 Astra) in the course of our discussions. I then extended the underlying ideas to a more general setting and tried to put the proofs in a form which is (hopefully) readable by humans. I also used ChatGPT to draft parts of the paper and to locate references. Any mistakes are my own.

This work was supported in part by a grant of access to OpenAI models through the ChatGPT for Academic Researchers program.

\section{Introduction}

Arzhantseva and P\u{a}unescu introduced linear sofic groups in
\cite{AP}, a generalization of sofic groups, as groups that are approximated by $\GL_n(\C)$ equipped with the normalized rank metric. We will refer to them as \emph{$\C$-linear sofic} groups, and similarly a group is $K$-linear sofic for a field $K$ if it is approximated by $\GL_n(K)$ with the normalized rank metric.

Recently there have been numerous counterexamples to approximations of groups in various metrics - nonsofic groups~\cite{OAISofic,KunThom}, non-MF groups~\cite{Eckhardt} and non-hyperlinear groups~\cite{ALT}. In addition, there were counterexamples that were found to Kaplansky's direct finiteness conjecture over fields of positive characteristic~\cite{OAIDFTwo,OAIDFOdd,BLMM,MD,JZ}. Arzhantseva and P\u{a}unescu~\cite[Theorem~7.4 and Proposition~2.8]{AP} have proved that linear soficity over $K$ implies direct finiteness of the group algebra, so these serve as groups that are not $K$-linear sofic in positive characteristic. As the group algebra in characteristic $0$ is always directly finite~\cite[pp.~122--123]{Kaplansky}, this strategy does not apply in this case.

In this paper, we give examples of groups which are
not $\C$-linear sofic. The main ingredient is a unitarization criterion (Theorem~\ref{thm:lambda}), which essentially allows us to reduce to maps into \emph{unitary} groups, where a small rank error is small in the normalized Hilbert-Schmidt norm. 

Given a finite symmetric generating set $S$ of $\Gamma$ and a finite set $R$ of triangular relations in $S$, denote by $\lambda$ the spectral gap of the normalized Laplacian of the link $L(S,R)$ (see Section~\ref{sec:links}). 
We will say that a $\rk$-asymptotic representation $\ph_k:\Gamma\to\GL_{n_k}(\C)$ is \emph{unitarizable in measure} if, after conjugating the maps $\ph_k$,
for any $g\in\Gamma$ and $\varepsilon>0$ the proportion of singular values
of $\ph_k(g)$ outside $(1-\varepsilon,1+\varepsilon)$
$\omega$-converges to $0$ (see Definition~\ref{def:unit_measure} and Proposition~\ref{prop:singular_values}).

\par\pagebreak[2]
\begin{samepage}
\begin{theorem} \label{thm:int_main}
    If $\lambda>\frac23$, then every $\rk$-asymptotic
    representation $\ph_k:\Gamma\to\GL_{n_k}(\C)$ is unitarizable in
    measure.
\end{theorem}
\end{samepage}

By a theorem of \.Zuk~\cite{Zuk03}, whenever $\lambda>\frac12$ the group has Kazhdan's property (T). Thus, the groups to which this criterion applies also have (T).

Theorem \ref{thm:int_main} does not immediately imply that $\Gamma$ is hyperlinear, as some elements can vanish in the unitary $\HS$ ultraproduct. However, this kernel can be proved to be locally indicable, giving the following theorem.

\begin{theorem}[Theorem~\ref{thm:extension}]
    If $\lambda>\frac23$ and $\Gamma$ is $\C$-linear sofic,
    then $\Gamma$ is an extension of a hyperlinear group by
    a locally indicable group.
\end{theorem}

Using the above, we can prove that the following groups are not $\C$-linear sofic.

\begin{theorem}[Proposition~\ref{prop:group_ring}]
    Let $H$ be a non-hyperlinear group and $K$ a finite field with $|K|>9$.
    Then the group
    \[
        \Gamma=\EL_3(K[H])
    \]
    is not $\C$-linear sofic.
\end{theorem}

\section{Notation}

For $A\in M_n(\C)$, we denote by $\rank(A)$ the integer rank of $A$ and by $\rk(A)=\frac{\rank(A)}{n}$ the normalized rank.
We write $\norm{A}_{\op}$ for the operator norm and
$\norm{A}_{\HS}=(\frac1n\Tr(A^*A))^{1/2}$ for the normalized Hilbert--Schmidt norm.

Fix a non-principal ultrafilter $\omega$ on $\mathbb N$ and a sequence
$(n_k)$ of positive integers. We denote by
\[
    \rkprod 
    \qquad\text{and}\qquad
    \HSprod
\]
the metric ultraproducts with respect to $d_{\rk}(A,B)=\rk(A-B)$
and $d_{\HS}(A,B)=\norm{A-B}_{\HS}$, respectively, i.e., we quotient the direct product by the normal subgroup of elements $\omega$-converging to $(I_{n_k})$. We denote the corresponding equivalence classes by $[A_k]_{\rk}$ and $[A_k]_{\HS}$.

A sequence of maps $\ph_k:\Gamma\to\GL_{n_k}(\C)$ is a
\emph{$\rk$-asymptotic representation} if the map
\[
    \ph=[\ph_k]_{\rk}\colon\Gamma\to\rkprod,\qquad
    g\mapsto[\ph_k(g)]_{\rk}
\]
is a homomorphism. We say that $(\ph_k)$ is \emph{separating} if $\ph$ is injective (cf.~\cite[Definition~4.1 and Proposition~4.4]{AP}). 

Recall that a countable group is $\C$-linear sofic (resp.\ hyperlinear)
if and only if it embeds
in $\rkprod$ (resp.\ $\HSprod$) for some sequence $(n_k)$.

\section{The Unitarity Defect}

Glebsky and Rivera~\cite[Proposition~3.4]{GR} have observed that M\"obius transformations applied to matrices, whenever defined, preserve the rank distance. Those with real coefficients are also $*$-maps. We will use the Cayley Transform
\[
    \phi(z)=\frac{z-1}{z+1}
\]

as it serves as a bijection between positive semidefinite operators and self-adjoint operators with spectrum in $[-1,1)$. This allows us to take arbitrary matrices and assign a bounded operator:

\begin{definition}
    Let $A\in M_n(\mathbb{C})$. Its \emph{unitarity defect} is the self-adjoint operator $D_A=\phi(A^*A)$.
\end{definition}

The unitarity defect satisfies the following properties:

\begin{proposition} \label{prop:C_prop}
    \leavevmode
    \begin{enumerate}
        \item The spectrum $\sigma(D_A)$ is contained in $[-1,1)$
        \item $D_A=0 \iff A \text{ is unitary}.$ 
        \item \label{item:C_inverse}If $A \in \GL_n(\C)$, then $D_{A^{-1}}=-D_{A^*}$.
        \item If $D\in\GL_n(\mathbb{C})$, then $\rank({D_{AD}-D_{BD}})=\rank({D_{A}-D_{B}})$.
        \item \label{item:C_unitary}For unitaries $U,V\in U(n)$ and $A\in \GL_n(\C)$, $D_{UAV}=V^*D_AV$
    \end{enumerate}
\end{proposition}

Proposition \ref{prop:C_prop} can be easily verified and uses the rank distance preservation of the Cayley map $\phi$.

\begin{proposition} \label{prop:tri_ine}
    For any $A,B\in \GL_n(\C)$,
    \[
        \norm{D_{AB}}_{\HS} \le \norm{D_A}_{\HS} +\norm{D_B}_{\HS}.
    \]
\end{proposition}

\begin{proof}
    Since $A^*A=|A|^2$, functional calculus gives
    \[
        D_A=\tanh(\log|A|),
        \qquad |D_A|=\tanh\bigl|\log|A|\bigr|.
    \]

    By Klyachko's theorem~\cite{Klyachko} (see also \cite[Theorem~4.2]{AMW}), there exist unitaries
    $U,V\in U(n)$ such that
    \[
        \log|AB|=U\log|A|U^*+V\log|B|V^*.
    \]

    Since $\tanh$ is nonnegative and concave on $[0,\infty)$,
    Bourin's inequality~\cite[Theorem~2.1]{Bourin} and unitary
    invariance give
    \begin{align*}
        \norm{D_{AB}}_{\HS}
        &= \norm{\tanh(\log|AB|)}_{\HS} \\
        &= \norm{\tanh\bigl(U\log|A|U^*
                    +V\log|B|V^*\bigr)}_{\HS} \\
        &\leq \norm{\tanh(\log|A|)}_{\HS}
             +\norm{\tanh(\log|B|)}_{\HS} \\
        &= \norm{D_A}_{\HS}+\norm{D_B}_{\HS}.
        \qedhere
    \end{align*}
\end{proof}

For a group $\Gamma$, a \emph{pseudo-length function} on $\Gamma$ is a function $\ell\colon\Gamma\to[0,\infty)$ satisfying
\[
    \ell(1)=0,\qquad \ell(g^{-1})=\ell(g),\qquad
    \ell(gh)\leq\ell(g)+\ell(h)
\]
for all $g,h\in\Gamma$.
By Proposition \ref{prop:C_prop}(\ref{item:C_inverse}) and the unitary equivalence of $A^*A$ and $AA^*$, we  have $\norm{D_{A^{-1}}}_{\HS}=\norm{D_{A}}_{\HS}$, and together with Proposition \ref{prop:tri_ine} it follows that $\ell_n(A)\vcentcolon =\norm{D_{A}}_{\HS}$, defined on $M_n(\C)$, is a valid pseudo-length function when restricted to $\GL_n(\C)$, and it vanishes precisely on the unitaries. We may therefore think of $\ell_n$ as a measure of the failure of a matrix to be unitary. Crucially, low rank perturbations correspond to a small change in $\ell_n$:

\begin{proposition} \label{prop:low_rk}
    Let $A,\eta\in M_n$. Then 
    \[
        |\ell_n(A+\eta)-\ell_n (A)| \le \sqrt{2\rk(\eta)}.
    \]
\end{proposition}

\begin{samepage}
\begin{proof}
    By \cite[Proposition~3.4]{GR},
    \begin{align*}
        r\vcentcolon = \rk(D_{A+\eta}-D_A)
        &=\rk\bigl((A+\eta)^*(A+\eta)-A^*A\bigr)\\
        &=\rk\bigl((A+\eta)^*\eta+\eta^*A\bigr)
        \leq 2\rk(\eta).
    \end{align*}
    It is elementary to prove that any $X\in M_n(\C)$ satisfies
    the inequality $\norm{X}_{\HS}\leq
    \sqrt{\rk(X)}\cdot\norm{X}_{\op}$.
    Let $P$ be the orthogonal projection onto
    $\ker(D_{A+\eta}-D_A)^\perp$. Thus,
    \begin{align*}
        \ell_n(A+\eta)
        &=\norm{D_A(I-P)+D_{A+\eta}P}_{\HS}\\
        &\leq\norm{D_A}_{\HS}
            +\sqrt{r}\cdot\norm{D_{A+\eta}}_{\op}\\
        &\leq\ell_n(A)+\sqrt{2\rk(\eta)}.
    \end{align*}
    The result follows by symmetry.
\end{proof}

It follows from Proposition \ref{prop:low_rk} that the metric ultraproduct $\rkprod$ admits a well defined pseudo-length function 
\[
    \ell_{\UD}([x_k]_{\rk})\vcentcolon = \ultlim \ell_{n_k}(x_k).
\]

A $\rk$-asymptotic representation $\ph_k:\Gamma \to \GL_{n_k}(\C)$ then induces a well-defined pseudo-length function on $\Gamma$ via $\ell_{\UD}(\ph(g))$. 

\end{samepage}

\begin{definition}\label{def:unit_measure}
    Let $\ph_k:\Gamma \to \GL_{n_k}(\C)$ be a $\rk$-asymptotic representation. We say that $\ph$ is \emph{unitarizable in measure} if there is a $M\in \rkprod$ such that $\ell_{\UD} (M\ph(g)M^{-1})=0$ for any $g\in \Gamma$.
\end{definition}

Notice that unitarizability in measure is weaker than being conjugate to a map into $U \left( \rkprod \right)$; the conjugated maps can be normal matrices with eigenvalues close to the unit circle, so that they are unitary in the HS ultraproduct but not in the rank ultraproduct.

\begin{proposition}\label{prop:singular_values}
    Let $A\in\GL_n(\C)$ and let $\varepsilon=\bigl(\frac53\ell_n(A)\bigr)^{2/3}$.
    Then there is a matrix $\tilde{A}\in\GL_n(\C)$ whose singular values
    are contained in $[1-\varepsilon,1+\varepsilon]$ and such that
    $\rk(\tilde{A}-A)\leq\varepsilon$.
\end{proposition}

\begin{proof}
    The argument is similar to \cite[Lemma~2]{Glebsky}. Observe that for any $t\geq0$,
    \[
        \frac35\min\{1,|t-1|\}\leq|\phi(t^2)|
        =\frac{t+1}{t^2+1}|t-1|\leq 2|t-1|.
    \]
    
   Denoting the singular values of $A$ by $\sigma_1,\ldots,\sigma_n$,
we have
\[
    \ell_n(A)^2=\frac1n\sum_{j=1}^n\phi(\sigma_j^2)^2.
\]

    Replace each $\sigma_j$ outside $[1-\varepsilon,1+\varepsilon]$ by $1$
    in a singular value decomposition of $A$ and denote the resulting
    matrix by $\tilde{A}$. For $0<\varepsilon<1$, Markov's inequality gives
    \[
        \rk(\tilde{A}-A)
        =\frac1n\bigl|\{j:|\sigma_j-1|>\varepsilon\}\bigr|
        \leq\frac{25\ell_n(A)^2}{9\varepsilon^2}=\varepsilon.
    \]
    The cases $\varepsilon=0$ and $\varepsilon\geq1$ are immediate.
\end{proof}

\section{Links of triangular relations}\label{sec:links}

Let $S$ be a finite symmetric generating set of $\Gamma$.
A \emph{triangular relation} is a triple $(s,t,u)\in S^3$ such that
$stu=1$ in $\Gamma$ . Given a finite family $R$ of triangular relations,
the \emph{link} $L=L(S,R)$ is the multigraph with vertex set $S$ in
which each $(s,t,u)\in R$ contributes the three edges
\[
    \{s,t^{-1}\},\qquad \{t,u^{-1}\},\qquad \{u,s^{-1}\}.
\]
The relations in $R$ need not form a presentation of $\Gamma$ with
generating set $S$.

For a triangular presentation, taking the generators and their formal
inverses as vertices gives the link of the unique vertex of the
presentation complex. This description of the link as the star graph
of a presentation goes back to Whitehead
(see~\cite[Exercise~I.8A.3(2)]{BH}).

Throughout the rest of the paper, unless otherwise stated, we fix a finitely generated group $\Gamma$ and a finite symmetric generating set $S$ ,$1\notin S$, and $R$ a finite collection of
triangular relations in $S$ such that every generator
appears in some relation (or its inverse does).
Let $m(s,t)$ be the number of edges
joining $s$ and $t$ (counting multiplicity), and let
$\deg(s)=\sum_{t\in S}m(s,t)$. The random walk operator $M_L$ on $L$ and its stationary
distribution $\mu$ are given by
\[
    (M_Lf)(s)=\frac{1}{\deg(s)}\sum_{t\in S}m(s,t)f(t),
    \qquad
    \mu(s)=\frac{\deg(s)}{2|E(L)|}.
\]
The \emph{normalized Laplacian} of $L$ is $\Delta=I-M_L$ on
$\ell^2(S,\mu)$. We denote by $\lambda$ its second smallest eigenvalue,
counted with multiplicity. 

The use of spectral gaps of links to prove vanishing of cohomology
goes back to Garland~\cite{Garland}. Ballmann and
\'Swi\k{a}tkowski~\cite{BS} and, independently, \.Zuk~\cite{Zuk96}
applied this method to Kazhdan's property~$(T)$ for groups acting
on simplicial complexes. For a triangular presentation,
\.Zuk's criterion~\cite[\S7.1, Proposition~6]{Zuk03} states that if
$\lambda>\frac12$, then $\Gamma$ has property~$(T)$.
See also~\cite[Definition~2.12 and Theorem~2.13]{KK} for the
convention on edges and multiplicities used here.

\begin{definition}
    Let $\mu$ be a finitely supported symmetric probability measure on
    $\Gamma$ and let $\pi:\Gamma \to \HH$ be a map to a Hilbert space $\HH$.
    The map $\pi$ is \emph{$\mu$-harmonic} if
    \[
        \sum_{s\in\Gamma}\mu(s)\pi(s)=0.
    \]
\end{definition}

For the stationary distribution $\mu$ of a regular link $L$, the above condition reduces to
$\sum_{s\in S}\pi(s)=0$. For cocycles this is precisely the
harmonicity condition used by Oppenheim~\cite[\S5]{Oppenheim}.
Here we allow arbitrary maps and use the stationary distribution of $L$.

We can now state the main technical lemma which will imply  unitarization in measure of asymptotic representations:

\begin{lemma} \label{lem:main}
    Let $\HH$ be a Hilbert space and $\pi:\Gamma \to \HH$ a $\mu$-harmonic map such that $g \mapsto \norm{\pi(g)}$ is a pseudo-length function. 
    Let $c\in\R$, and suppose that for every $(s_1,s_2,s_3)\in R$  we have
    \[
        \sum_{i=1}^3
        \operatorname{Re}\ip{\pi(s_i)}{\pi(s_{i+1}^{-1})}
        \geq c\sum_{i=1}^3\norm{\pi(s_i)}^2,
    \]
    where the indices are modulo $3$.\\
    If $\lambda>1-c$, then $\pi \equiv0$.
\end{lemma}

To illustrate the usefulness of Lemma \ref{lem:main}, we use it to recover Zuk's criterion for property (T).

Observe that $\mu(s)=\mu(s^{-1})$ for
every $s\in S$. Extending $\mu$ by zero to $\Gamma$ gives a symmetric
probability measure with support $S$.

Recall that $\Gamma$ has property (T) if and only if for every
unitary representation $\rho:\Gamma\to U(\HH)$, every
$\mu$-harmonic $1$-cocycle with coefficients in $\rho$
vanishes ~\cite[Theorem~3.3]{Creutz}. Suppose that $\Gamma$ does not have
property (T) and choose a nonzero \(\mu\)-harmonic \(1\)-cocycle \(b\). The map $\pi(g)=b(g^{-1})$
is $\mu$-harmonic since
\[
    \sum_{s\in S}\mu(s)\pi(s)
    =\sum_{s\in S}\mu(s)b(s^{-1})
    =\sum_{s\in S}\mu(s)b(s)=0.
\]
The cocycle identity implies that $g\mapsto\norm{\pi(g)}$ is a
pseudo-length function. For any triangle $stu=1$ we have \[
\|\pi(s)-\pi(t^{-1})\|=\|\pi(u)\|,
\]
and similarly for the cyclic shifts. Thus,
\[
\begin{aligned}
&\operatorname{Re}\langle\pi(s),\pi(t^{-1})\rangle
+\operatorname{Re}\langle\pi(t),\pi(u^{-1})\rangle\\
&\quad+\operatorname{Re}\langle\pi(u),\pi(s^{-1})\rangle\\
&=\frac12\left(\|\pi(s)\|^2+\|\pi(t)\|^2+\|\pi(u)\|^2\right).
\end{aligned}
\]

Thus Lemma~\ref{lem:main} applies with \(c=\frac12\). If \(\lambda>\frac12\), then \(\pi\equiv0\), contradicting our choice of \(b\).

\begin{proof}[proof of Lemma \ref{lem:main}]

 Since $\pi$ is $\mu$-harmonic, the variational characterization
    of the spectral gap~\cite[\S1.4, equation~(1.13)]{Chung}, applied
    coordinatewise with edge weights $m(s,t)$, gives
    \[
        \lambda\sum_{s\in S}\deg(s)\norm{\pi(s)}^2
        \leq \sum_{\{s,t\}\in E(L)}
        \norm{\pi(s)-\pi(t)}^2.
    \]
    When $L$ is connected, \cite[Proposition~5.3.1]{BHV} gives
    this inequality directly for $\HH$-valued functions.
    On the other hand, for every $(s_1,s_2,s_3)\in R$, by the
    symmetry of the pseudo-length function and our assumption,
    \begin{align*}
        &\sum_{i=1}^3
        \norm{\pi(s_i)-\pi(s_{i+1}^{-1})}^2\\
        &=2\sum_{i=1}^3\norm{\pi(s_i)}^2
        -2\sum_{i=1}^3
        \operatorname{Re}\ip{\pi(s_i)}{\pi(s_{i+1}^{-1})}\\
        &\leq 2(1-c)\sum_{i=1}^3\norm{\pi(s_i)}^2.
    \end{align*}
    Summing over all triangular relations in $R$, we obtain
    \begin{align*}
        \sum_{\{s,t\}\in E(L)}\norm{\pi(s)-\pi(t)}^2
        &\leq 2(1-c)\sum_{(s_1,s_2,s_3)\in R}
        \sum_{i=1}^3\norm{\pi(s_i)}^2\\
        &=(1-c)\sum_{s\in S}\deg(s)\norm{\pi(s)}^2,
    \end{align*}
    where the last equality follows from the fact that each
    occurrence of a letter contributes $1$ to its degree and
    $1$ to the degree of its inverse.
    Consequently,
    \[
        (\lambda-1+c)\sum_{s\in S}\deg(s)\norm{\pi(s)}^2
        \leq 0.
    \]
    Since $\lambda>1-c$, it follows that $\pi$ vanishes on $S$.
    The result follows by subadditivity, as $S$ generates $\Gamma$.
    
\end{proof}

\section{Spectral condition for unitarization in measure}

Our aim is to prove the following criterion for unitarization in measure:

\begin{theorem} \label{thm:lambda}

If $\lambda>\frac{2}{3}$, then every rk-asymptotic representation of $\Gamma$ is unitarizable in measure.

\end{theorem}

Theorem \ref{thm:lambda} can be thought of as an asymptotic version of unitarizability of finite dimensional representations, which is in fact already known to be satisfied under the weaker assumption $\lambda>\frac{1}{2}$; This follows from a theorem of Izeki-Nayatani~\cite[Theorem~1.2]{IN} (see also~\cite[Remark~5.6.2(v)]{BHV}), which implies that such groups have a fixed point for every isometric action on a Hadamard manifold. A representation $\ph:\Gamma\to \GL_n(\C)$ induces an isometric action on the symmetric space $\GL_n(\C)/U(n)$, which is a Hadamard manifold. A fixed point is then a coset $xU(n)$ satisfying for any $g \in \Gamma$, $ x^{-1}\ph(g)x\in U(n)$, so that $x$ unitarizes $\ph$. \\
It is therefore a natural question whether Theorem \ref{thm:lambda} holds for $\lambda>\frac{1}{2}$; We do not know whether this is true.

Let $\ph_k:\Gamma\to\GL_{n_k}(\C)$ be a $\rk$-asymptotic representation
and let $\ph:\Gamma\to\rkprod$ be the induced
homomorphism. We regard $D_{\ph(g)}=[D_{\ph_k(g)}]_{\HS}$ as an
element of the real Hilbert space ultraproduct of the self-adjoint
matrices with the normalized Hilbert--Schmidt inner product.
This is well defined, since for $A,B\in\GL_n(\C)$ the proof of
Proposition~\ref{prop:low_rk} gives
\[
    \norm{D_A-D_B}_{\HS}
    \leq \sqrt{\rk(D_A-D_B)}\,\norm{D_A-D_B}_{\op}
    \leq 2\sqrt{2\rk(A-B)}.
\]

The map $\pi$ in Lemma \ref{lem:main} will be the unitarity defect, for which we have proven that $\norm{\pi(g)}$ is a pseudo-length function.

We will need the following lemma. We will need it in the case of $M_n(\C)$, but we state it for general $C^*$-algebras with tracial states.

\begin{lemma} \label{lem:ineq}
    Let $(\A,\tau)$ be a unital $C^*$-algebra equipped with a tracial state $\tau$. For $x\in \A$, let $D_x=(x^*x-1)(x^*x+1)^{-1}$.\\
    Then for any $a,b\in \A^+,$
    \[
        \tau(D_aD_{ba})
        +\tau(D_bD_{ab})
        \geq\frac12\tau((D_a+D_b)^2).
    \]
\end{lemma}

\begin{proof}
    Since the positive invertible elements are dense in $\A^+$, by
    continuity it suffices to prove the inequality for invertible $a,b$.
    In this case, functional calculus gives $\norm{D_a}_{\op}<1$ and
    $\norm{D_b}_{\op}<1$, so $1+D_bD_a$ is invertible.
    Denote \[
    z=(D_a+D_b)(1+D_bD_a)^{-1}.
    \]
    Observe that \[
    1 \pm z = (1\pm D_b)(1 \pm D_a)(1+D_bD_a)^{-1}.
    \]
    \\Functional calculus gives also $(1+D_x)(1-D_x)^{-1}=x^2$, and equivalently $(1+D_x)=(1-D_x)x^2$ whenever $x\ge0$. Thus, \[
    \begin{aligned}
        \phi^{-1}(z)
        &=(1+z)(1-z)^{-1}\\
        &=(1+ D_b)(1 + D_a)(1 - D_a)^{-1}(1 -D_b)^{-1}\\
        &=(1+ D_b)a^2(1 -D_b)^{-1}\\
        &=(1- D_b)b^2a^2(1 -D_b)^{-1}\\
        &=sba^2bs^{-1},
    \end{aligned}
    \]
    where we denoted $s=(1- D_b)b$. Applying $\phi$ to both sides we have \[
    z=\phi(sba^2bs^{-1})=s\phi(ba^2b)s^{-1}=sD_{ab}s^{-1}.
    \]
    As $s$ commutes with $b$, we have by traciality \[
    \tau(D_bD_{ab})=\tau(sD_bD_{ab}s^{-1})=\tau(D_bz).
    \]
Thus,
\begin{align*}
    \tau(D_bD_{ab})
    &=\tau(D_bz)\\
    &=\tau\bigl((D_bD_a+D_b^2)(1+D_bD_a)^{-1}\bigr)\\
    &=1-\tau\bigl((1-D_b^2)(1+D_bD_a)^{-1}\bigr).
\end{align*}
Switching $a$ and $b$, we similarly have

\begin{align*}
    \tau(D_aD_{ba})
    &=\tau\bigl((D_aD_b+D_a^2)(1+D_aD_b)^{-1}\bigr)\\
    &=1-\tau\bigl((1-D_a^2)(1+D_aD_b)^{-1}\bigr).
\end{align*}

Moreover, for any self-adjoint $x$ and any $y\in\A$, traciality gives
\[
    \operatorname{Re}\tau(xy)
    =\frac12\bigl(\tau(xy)+\tau(y^*x)\bigr)
    =\tau\bigl(x\operatorname{Re}(y)\bigr).
\]
In particular, $\tau(xy)$ is real if $y$ is also self-adjoint.
Since $(1+D_aD_b)^{-1}=\bigl((1+D_bD_a)^{-1}\bigr)^*$, we have
\begin{align*}
    &\tau(D_aD_{ba})+\tau(D_bD_{ab})\\
    &\quad=2-\tau\bigl((2-D_a^2-D_b^2)
    \operatorname{Re}\bigl((1+D_bD_a)^{-1}\bigr)\bigr).
\end{align*}

Now, by Lin's inequality (see~\cite[Lemma~2]{Lin}, whose proof applies to any unital $C^*$-algebra), for any invertible $K$ such that
$\operatorname{Re}(K)>0$, we have
\[
    \operatorname{Re}(K^{-1})\leq\bigl(\operatorname{Re}(K)\bigr)^{-1}.
\]

Setting $K=1+D_bD_a$, since $D_bD_a$ is a strict contraction, we have $0<\operatorname{Re}(K)<2$, so Lin's inequality applies. Thus,

\begin{align*}
    &\tau(D_aD_{ba})+\tau(D_bD_{ab})\\
    &\quad\geq 2-\tau\Bigl((2-D_a^2-D_b^2)
        \bigl(\operatorname{Re}(1+D_bD_a)\bigr)^{-1}\Bigr)\\
    &\quad=\tau\Bigl((D_a^2+D_b^2+2\operatorname{Re}(1+D_bD_a)-2)
        \bigl(\operatorname{Re}(1+D_bD_a)\bigr)^{-1}\Bigr)\\
    &\quad=\tau\Bigl((D_a+D_b)^2
        \bigl(\operatorname{Re}(1+D_bD_a)\bigr)^{-1}\Bigr)\\
    &\quad\geq\frac12\tau((D_a+D_b)^2).
\end{align*}
    
\end{proof}

The following proposition shows where the constant $\frac{2}{3}$ comes from:

\begin{proposition}\label{prop:triangle-defect}
  For any $A,B,C\in M_n(\C)$ such that $ABC=I_n$,
  \[
    \begin{aligned}
        &\ip{D_A}{D_{B^{-1}}}+\ip{D_B}{D_{C^{-1}}}+\ip{D_C}{D_{A^{-1}}}\\
        &\qquad\ge \frac{1}{3}\bigl(\norm{D_A}_{\mathrm{HS}}^2+\norm{D_B}_{\mathrm{HS}}^2+\norm{D_C}_{\mathrm{HS}}^2\bigr).
    \end{aligned}
  \]
\end{proposition}

\begin{proof}
    We can reduce to the case that $A,B$ (or any pair, by cyclic symmetry) are positive. Notice that the transformation 
    \[
        A\mapsto UAV^*,\qquad B\mapsto VBW^*,\qquad C\mapsto WCU^*
    \]
    for unitary $U,V,W$ preserves the cyclic product $ABC=I_n$, by unitary bi-invariance it preserves $\norm{\cdot}_{HS}$, and by Proposition~\ref{prop:C_prop}(\ref{item:C_unitary}), letting $\tau$ be the normalized trace,
    \begin{align*}
        \ip{D_{UAV^*}}{D_{(VBW^*)^{-1}}}
        &=\tau\bigl(VD_AD_{B^{-1}}V^*\bigr)\\
        &=\tau(D_AD_{B^{-1}})
    \end{align*}
    and similarly for the other two summands. We may therefore assume that $A,B\ge 0$ (using the polar decomposition), and then since $C=B^{-1}A^{-1}$, the LHS equals
    \[
        \tau(D_AD_{B^{-1}})+\tau(D_BD_{AB})+\tau(D_{(AB)^{-1}}D_{A^{-1}}).
    \]
    By Proposition~\ref{prop:C_prop}(\ref{item:C_inverse}) and Lemma~\ref{lem:ineq},
    \begin{align*}
        &=-\tau(D_AD_B)+\tau(D_BD_{AB})+\tau(D_AD_{BA})\\
        &\ge \frac12\tau\bigl((D_A+D_B)^2\bigr)-\tau(D_AD_B)\\
        &=\frac12\bigl(\tau(D_A^2)+\tau(D_B^2)\bigr)\\
        &=\frac12\bigl(\norm{D_A}_{\mathrm{HS}}^2+\norm{D_B}_{\mathrm{HS}}^2\bigr).
    \end{align*}
   A similar estimate gives the same for the pairs $A,C$ and $B,C$, and averaging over all three pairs gives the desired bound.
    
\end{proof}

For each $(s_1,s_2,s_3)\in R$, apply Proposition~\ref{prop:triangle-defect}
to the matrices
\[
    \ph_k(s_1),\qquad \ph_k(s_2),\qquad
    \bigl(\ph_k(s_1)\ph_k(s_2)\bigr)^{-1}.
\]
Since $s_3=(s_1s_2)^{-1}$, the third sequence represents $\ph(s_3)$
in the rank ultraproduct. Its unitarity defect therefore represents $D_{\ph(s_3)}$
in the Hilbert space ultraproduct, as discussed above. Passing to the ultralimit gives the
following corollary.

\begin{corollary}
    Let $\ph_k:\Gamma \to \GL_{n_k}(\C)$ be a $\rk$-asymptotic representation and $\pi(g)=D_{\ph(g)}$ its unitarity defect. Then for every  $(s_1,s_2,s_3)\in R$,
    \[
        \sum_{i=1}^3
        \ip{\pi(s_i)}{\pi(s_{i+1}^{-1})}
        \geq \frac{1}{3}\sum_{i=1}^3\norm{\pi(s_i)}^2.
    \]
\end{corollary}
   
In order to prove Theorem \ref{thm:lambda}, it remains to prove that for any $\rk$-asymptotic representation $\ph_k:\Gamma \to \GL_{n_k}(\C)$, some conjugation $\tilde{\ph}$ of $\ph$ satisfies that the map $g\mapsto D_{\tilde{\ph}(g)}$ is $\mu$-harmonic. Then Lemma~\ref{lem:main} applies with $c=1/3$ by Proposition~\ref{prop:triangle-defect}.

\begin{proposition} \label{prop:harmonic}
    Let $\Gamma=\langle S\rangle$ be any finitely generated group and
    $\mu$ a symmetric probability measure supported on $S$.
    Let $\ph_k:\Gamma \to \GL_{n_k}(\C)$ be a $\rk$-asymptotic representation.
    Then $\ph$ is conjugate to a map $\tilde{\ph}$ for which the unitarity defect $\pi(g)=D_{\tilde{\ph}(g)}$ is $\mu$-harmonic.
\end{proposition}

\begin{proof}
    Fix $k$ and consider the simultaneous conjugacy orbit
    \[
        \mathcal{C}_k=
        \left\{\bigl(M\ph_k(s)M^{-1}\bigr)_{s\in\operatorname{supp}\mu}
        : M\in\GL_{n_k}(\C)\right\}.
    \]
   Let $f(A)=\log\det(I+A^*A)$ and let
    $(A_s)_{s\in\operatorname{supp}\mu}$ be a tuple at which
    \[
        \sum_{s\in\operatorname{supp}\mu}\mu(s)f(A_s)
    \]
    attains its minimum over $\overline{\mathcal{C}_k}$.
    Such a minimizer exists since $f(A)\geq\log(1+\norm{A}_{\op}^2)$
    and hence the above function has compact sublevel sets. 

    For any $A\in\GL_{n_k}(\C)$ and any self-adjoint $H$,
    Jacobi's formula gives
    \begin{align*}
        \left.\frac{d}{dt}\right|_{t=0} f(Ae^{tH})
        &=2\Tr\bigl(HA^*A(I+A^*A)^{-1}\bigr)\\
        &=\Tr\bigl(H(I+D_A)\bigr).
    \end{align*}
    Since $f(A)=f(A^*)$, it follows that
    \begin{align*}
        \left.\frac{d}{dt}\right|_{t=0} f(e^{tH}Ae^{-tH})
        &=\Tr\bigl(H(D_{A^*}-D_A)\bigr)\\
        &=-\Tr\bigl(H(D_A+D_{A^{-1}})\bigr).
    \end{align*}
    The closure $\overline{\mathcal{C}_k}$ is invariant under simultaneous conjugation.
    Hence, by minimality, the derivative of
    $\sum_s\mu(s)f(e^{tH}A_se^{-tH})$ at $t=0$ vanishes for every
    self-adjoint $H$. Thus
    \[
        \sum_s\mu(s)\bigl(D_{A_s}+D_{A_s^{-1}}\bigr)=0.
    \]

    Since $(A_s)_s\in\overline{\mathcal{C}_k}$, by continuity we may
    choose $M_k\in\GL_{n_k}(\C)$ such that, denoting
    $\tilde{\ph}_k=M_k\ph_k M_k^{-1}$,
    \[
        \left\|\sum_s\mu(s)
        \bigl(D_{\tilde{\ph}_k(s)}+D_{\tilde{\ph}_k(s)^{-1}}\bigr)
        \right\|_{\HS}\leq\frac1k.
    \]
    
    Passing to the Hilbert space ultraproduct and using the symmetry
    of $\mu$, we obtain
    \[
        0=\sum_s\mu(s)
          \bigl(D_{\tilde{\ph}(s)}+D_{\tilde{\ph}(s^{-1})}\bigr)
         =2\sum_s\mu(s)D_{\tilde{\ph}(s)}.
    \]
    Thus $g\mapsto D_{\tilde{\ph}(g)}$ is $\mu$-harmonic.
\end{proof}

We can now prove Theorem \ref{thm:lambda}.

\begin{proof}[Proof of Theorem~\ref{thm:lambda}]
    Let $\ph_k:\Gamma\to\GL_{n_k}(\C)$ be a
    $\rk$-asymptotic representation and let $\mu$ be the
    stationary distribution of the link $L$.
    By Proposition~\ref{prop:harmonic}, after conjugating
    $\ph$, we may assume that the map
    $\pi(g)=D_{\ph(g)}$ is $\mu$-harmonic.
    Since $g\mapsto\norm{\pi(g)}=\ell_{\UD}(\ph(g))$
    is a pseudo-length function, Corollary~5.4 implies that $\pi$ satisfies
    the assumptions of Lemma~\ref{lem:main} with $c=1/3$.
    Thus $\pi\equiv0$, and $(\ph_k)$ is unitarizable
    in measure.
\end{proof}

\section{Linear soficity and hyperlinearity}

If $\lambda>\frac23$, Theorem~\ref{thm:lambda} allows us to pass from a
separating $\rk$-asymptotic representation of $\Gamma$ to a homomorphism
into the $\HS$-ultraproduct of unitaries. A unitary matrix can be arbitrarily
close to $I_n$ in norm and still be at rank distance $1$ from it, so it
is not clear that this homomorphism is injective. We prove that its kernel
is \emph{locally indicable}, that is, every nontrivial finitely generated
subgroup of it maps onto $\Z$.

\begin{theorem} \label{thm:extension}
   If $\lambda>\frac23$ and $\Gamma$ is $\C$-linear sofic,
    then $\Gamma$ is an extension of a hyperlinear group by
    a locally indicable group. That is, there exists a locally
    indicable normal subgroup $N\trianglelefteq\Gamma$ such
    that $\Gamma/N$ is hyperlinear.
\end{theorem}

We will only need the following proposition.

\begin{proposition} \label{prop:loc_ind}
    Let $\Lambda$ be a nontrivial finitely generated group admitting a
    separating $\rk$-asymptotic representation
    $\ph_k:\Lambda\to\GL_{n_k}(\C)$ such that for any $g\in\Lambda$,
    \[
        \ultlim\norm{\ph_k(g)-I_{n_k}}_{\HS}=0.
    \]
    Then $\Lambda$ is indicable.
\end{proposition}

\begin{proof}
    If $\Lambda$ has infinite abelianization, then it is clearly indicable.
    Suppose therefore that $\Lambda$ has finite abelianization.
    Let $T=\{t_1,\ldots,t_\ell\}$ be a finite generating set of $\Lambda$.
    Denote by $\Delta=(t_1-1,\ldots,t_\ell-1)$ the augmentation ideal of
    $\C\Lambda$. By \cite[Theorem~6.1.11]{Weibel},
    $\Delta/\Delta^2\cong\Lambda_{\mathrm{ab}}\otimes_{\Z}\C=0$.
    Since $\Delta=\sum_{j=1}^\ell\C\Lambda(t_j-1)$, we have
    $\Delta=\Delta^2=\sum_{j=1}^\ell\Delta(t_j-1)$. Thus we can write
    \[
        t_i-1=\sum_{j=1}^\ell\alpha_{ij}(t_j-1),
        \qquad \alpha_{ij}\in\Delta.
    \]

    By \cite[Lemma~2]{Glebsky}, applied to $\ph_k(g)-I_{n_k}$, we may
    perturb each $\ph_k(g)$ in rank so that
    $\ultlim\norm{\ph_k(g)-I_{n_k}}_{\op}=0$ for any $g\in\Lambda$.
    We may clearly assume that $\ph_k(1)=I_{n_k}$. Extending $\ph_k$
    linearly to $\C\Lambda$, we get
    $\ultlim\norm{\ph_k(\alpha_{ij})}_{\op}=0$ since $\alpha_{ij}\in\Delta$.

    Let $P_k$ be the orthogonal projection onto
    \[
        \bigcap_{i=1}^\ell\ker\left(\ph_k(t_i-1)-
            \sum_{j=1}^\ell\ph_k(\alpha_{ij})\ph_k(t_j-1)\right).
    \]
    Since $(\ph_k)$ is a $\rk$-asymptotic representation, we have
    $\ultlim\rk(P_k)=1$. For fixed $k$, let $1\le M\le\ell$ be such
    that $\norm{\ph_k(t_M-1)P_k}_{\op}$ is maximal. Then
    \[
        \norm{\ph_k(t_M-1)P_k}_{\op}
        \leq \norm{\ph_k(t_M-1)P_k}_{\op}
        \sum_{j=1}^\ell\norm{\ph_k(\alpha_{Mj})}_{\op}.
    \]
    The sum is less than $1$ for $\omega$-many $k$, so that
    $\ph_k(t_i-1)P_k=0$ for all $i$ and all such $k$. It follows that
    $\ultlim\rk(\ph_k(t_i-1))=0$ for every $i$, contradicting rank separation.
\end{proof}

\begin{proof}[Proof of Theorem~\ref{thm:extension}]
    Let $(\ph_k)$ be a separating $\rk$-asymptotic representation of
    $\Gamma$. By Theorem~\ref{thm:lambda} and
    Proposition~\ref{prop:singular_values}, after conjugating and changing
    representatives we may assume that for any $g\in\Gamma$,
    \[
        \ultlim\norm{\ph_k(g)-U_k(g)}_{\op}=0,
    \]
    where $U_k(g)$ is the unitary part of the polar decomposition of
    $\ph_k(g)$. For any $g,h\in\Gamma$, the matrices
    $\ph_k(gh)-\ph_k(g)\ph_k(h)$ are bounded in operator norm for
    $\omega$-many $k$ and their normalized rank tends to $0$ along
    $\omega$. Thus their $\HS$-norm also tends to $0$, so that
    \[
        \Gamma\longrightarrow\HSprod,\qquad g\longmapsto[U_k(g)]_{\HS}
    \]
    is a homomorphism. Its kernel consists precisely of the $g$ for which
    $\ultlim\norm{\ph_k(g)-I_{n_k}}_{\HS}=0$, and is therefore locally
    indicable by Proposition~\ref{prop:loc_ind}.
\end{proof}

\subsection{Non \texorpdfstring{$\C$}{C}-linear sofic groups}

The existence of non hyperlinear groups has first been proven by Alekseev, Liu and Thom~\cite[Corollary~C]{ALT}, building on \cite{KunThom,ThomCentral}. For example, Fournier-Facio
proved that for $n$ large enough the Brin--Thompson group $nV$ is not
hyperlinear \cite[Theorem~A.1]{SS}. We will see in Proposition \ref{prop:group_ring}
that given any non-hyperlinear group we can construct a group which is not
$\C$-linear sofic. We will need the following lemma.

\begin{lemma}\label{lem:EL_link}
    Let $H$ be a finitely generated group and $K$ a finite field. Then
    $\EL_3(K[H])$ admits a finite symmetric generating set and a family
    of triangular relations with $\lambda\geq 1-|K|^{-1/2}$.
\end{lemma}

\begin{proof}
    Let $V$ be the $K$-span of $1$ and a finite symmetric generating set
    of $H$, and let $r$ be the permutation matrix corresponding to $(123)$.
    Denoting $x_{ij}(a)=I_3+aE_{ij}$, put
    \[
        A=x_{12}(V),\qquad A'=x_{23}(V),\qquad P=\langle A,A'\rangle.
    \]
    By \cite[Lemma~3.1 and Corollary~3.4]{KO}, $P$ is finite and
    $S=PrP\cup Pr^{-1}P$ generates $\langle P,r\rangle=\EL_3(K[H])$.
    Take the relations
    \[
        (p_1rp_2^{-1},p_2rp_3^{-1},p_3rp_1^{-1}),\qquad p_1,p_2,p_3\in P.
    \]

    The bipartite graph with edges $\{pA,pA'\}$, $p\in P$, has spectral
    gap at least $1-|K|^{-1/2}$ by \cite[Theorems~4.6 and~4.8]{KO}.
    The double cosets are disjoint (compare the $(3,1)$-entries), and
    $P\cap r^{-1}Pr=A$, $P\cap rPr^{-1}=A'$. Thus $S$ is partitioned
    into the sets $Prp^{-1}$ and $Pr^{-1}p^{-1}$ indexed by $pA$ and
    $pA'$, respectively. For fixed $p_2=p$ the first edge runs once
    over all pairs between these two sets. By cyclic symmetry each
    edge thus gives a complete bipartite graph with $|P|$ vertices on
    each side and multiplicity three. This only adds zeros to the
    spectrum of the random walk.
\end{proof}

\begin{proposition}\label{prop:group_ring}
    Let $H$ be a non-hyperlinear group and $K$ a finite field with $|K|>9$. Then the group \[
    \Gamma=\EL_3(K[H])
    \]
    is not $\C$-linear sofic.
\end{proposition}

\begin{proof}
    We may assume that $H$ is finitely generated. Indeed, since
    hyperlinearity is local, $H$ has a finitely generated non-hyperlinear
    subgroup $H_0$, and clearly $\EL_3(K[H_0])\leq\Gamma$.

    Suppose that $\Gamma$ is $\C$-linear sofic. By Lemma~\ref{lem:EL_link}
    we have $\lambda\geq 1-|K|^{-1/2}>2/3$.
    Thus by Theorem \ref{thm:extension} there is a locally indicable
    normal subgroup $N$ of $\Gamma$ such that $\Gamma/N$ is hyperlinear.

    We claim that $H'$ embeds in $\Gamma/N$. Since $H/H'$ is abelian,
    this would imply that $H$ is hyperlinear
    \cite[Corollary~1.2]{BrudeSasyk}, a contradiction.

    Denote $\iota(g)=\diag(g,1,1)$ for $g\in H$. Observe that $\iota(H')\leq\Gamma$.
    Indeed, for any $a,b\in H$, denoting by $h_{ij}(a)$ the diagonal
    matrix with $a,a^{-1}$ in positions $i,j$ and $1$ elsewhere, we have
    \begin{align*}
        h_{ij}(a)&=w_{ij}(a)w_{ij}(-1),\qquad
        w_{ij}(a)=x_{ij}(a)x_{ji}(-a^{-1})x_{ij}(a),\\
        \iota([a,b])&=[h_{12}(a),h_{13}(b)].
    \end{align*}
    Now if $\iota(g)\in N$ for some $1\ne g\in H'$, then by normality
    \[
        [\iota(g),x_{12}(1)]=x_{12}(g-1)\in N.
    \]
    But $x_{12}(g-1)$ has order $\operatorname{char}(K)$ and $N$ is torsion free.
\end{proof}

\end{document}